\documentclass[12pt,letterpaper]{article}
\usepackage[T1]{fontenc}
\usepackage[utf8]{inputenc}
\usepackage{lmodern}
\usepackage{amsmath,amssymb,amsthm}
\usepackage{microtype}
\usepackage[margin=28mm,top=26mm,bottom=28mm,footskip=14mm]{geometry}
\usepackage{booktabs,enumitem,needspace}
\usepackage{tikz}
\usetikzlibrary{arrows.meta}
\usepackage{setspace}
\usepackage[hidelinks,pdfencoding=auto,psdextra]{hyperref}
\usepackage{bookmark}
\hypersetup{pdftitle={On four conjectures of Mader concerning connectivity in digraphs},
  pdfauthor={Jifu Lin and Hechao Liu},pdfkeywords={digraphs, strong connectivity, arc connectivity, minimum semidegree}}
\setlist[enumerate]{label=\textup{(\roman*)},leftmargin=2em,itemsep=3pt,topsep=4pt}
\newtheorem{conjecture}{Conjecture}[section]
\newtheorem{theorem}{Theorem}[section]
\newtheorem{lemma}[theorem]{Lemma}
\newtheorem{corollary}[theorem]{Corollary}
\newcommand{\claim}[2]{\par\medskip\Needspace{3\baselineskip}%
  \noindent\textbf{Claim #1.}\enspace\emph{#2}\par\nobreak\smallskip}
\newcommand{\sm}{\setminus}
\newcommand{\cB}{\mathcal B}
\newcommand{\cL}{\mathcal L}
\newcommand{\toall}{\longrightarrow}
\title{\bfseries\Large Vertex deletion and connectivity in digraphs}

\author{Jifu Lin\thanks{School of Mathematical Sciences, East China Normal
University, Shanghai, China.\newline\mbox{Email: \nolinkurl{jifulin01@163.com}.}}
\and Hechao Liu\thanks{Corresponding author. School of Mathematics and
Statistics, Hubei Normal University, Huangshi 435002, P.R. China.
\mbox{Email: \nolinkurl{hechaoliu@yeah.net}.}}}
\date{}
\begin{document}
\maketitle
\vspace{-1.7em}
\begin{abstract}
We settle four conjectures of Mader concerning connectivity in digraphs, two affirmatively and two negatively.
For positive integers $k,\ell,m$, let $D$ be a $k$-strong digraph of
minimum semidegree at least $2k\ell+m-1$. We prove that $D$ contains
a nonempty subdigraph $H$ with $\max\{\delta^+(H),\delta^-(H)\}\ge m-1$
such that $D-W$ is $k$-strong for every $W\subseteq V(H)$ of size
at most $\ell$. We give sharper bounds and extend the result to
$k$-arc-connectivity. We deduce that every critically $k$-arc-connected
digraph has minimum semidegree at most $2k-1$, with equality possible
for every $k$.
We disprove both path conjectures by constructing oriented graphs
and general digraphs in which deleting any weakly connected set of
the prescribed order destroys $k$-strong connectivity. In each class
the minimum semidegree can exceed the proposed bound by an arbitrarily
large constant.
We also settle the arc-deletion conjecture of Chu, Park and Ryu
for paths of order three and bound the number of possible middle vertices.
\end{abstract}



\section{Introduction}

We consider four conjectures of Mader~\cite{M10R,M12,M17} on
vertex deletion. Theorem~\ref{thm:paths} disproves the two path
conjectures. Theorem~\ref{thm:sim} proves the conjecture on
simultaneous vertex deletion and implies the conjectured bound for
critically $k$-arc-connected digraphs (Corollary~\ref{cor:critical}).

Digraphs are finite, with no loops or parallel arcs. Opposite arcs
are allowed except in \emph{oriented graphs}.
The \emph{minimum semidegree} of $D$ is
$\delta^0(D)=\min\{\delta^+(D),\delta^-(D)\}$, where
$\delta^+$ and $\delta^-$ denote minimum outdegree and indegree.

A digraph is \emph{strong} if each vertex can reach every other
vertex. It is \emph{$k$-strong} if it has at least $k+1$ vertices and
remains strong after fewer than $k$ vertex deletions.
A digraph of order at least two is \emph{$k$-arc-connected} if it
remains strong after fewer than $k$ arc deletions. Equivalently, every
nonempty proper vertex set sends at least $k$ arcs to its complement.

All paths are directed. A path of order $m$ has length $m-1$.
We write $D-W=D[V(D)\sm W]$. A set $W$ is \emph{weakly connected}
if the underlying graph of $D[W]$ is connected. Throughout,
$k,\ell,m$ are positive integers.

\subsection{Deleting the vertices of a path}

In a $k$-strong digraph $D$, a directed path (or \emph{dipath}) $P$
is \emph{removable} if $D-V(P)$ is $k$-strong. Mader~\cite{M91,M10R}
proved that a removable vertex exists if $\delta^0(D)\ge2k$, or if
$D$ is oriented and $\delta^0(D)\ge\lfloor(3k+1)/2\rfloor$.
We state Mader's Conjectures~2 and~3 in~\cite[p.~557]{M10R}
in terms of path order.

\Needspace{10\baselineskip}
\begin{conjecture}[Maderr~\cite{M10R}]\label{conj:oriented}
Let $k$ be a positive integer and $r$ a nonnegative integer.
Every $k$-strong oriented graph $D$ with
$\delta^0(D)\ge\left\lfloor\frac{3k+1}{2}\right\rfloor+r$
contains a removable dipath of order $2r+1$.
\end{conjecture}

\begin{conjecture}[Mader~\cite{M12}]\label{conj:general}
For all positive integers $k,m$, every $k$-strong digraph $D$
with $\delta^0(D)\ge2k+m-1$ contains a removable dipath of order $m$.
\end{conjecture}

For $m=2r+1$ the bound in Conjecture~\ref{conj:oriented} is
$\lfloor(3k+m)/2\rfloor$. Conjecture~\ref{conj:general} also
appears as Conjecture~2 in~\cite{M12} and in the survey of
Tian and Meng~\cite{TM}. Its bound permits $m$ successive vertex
deletions by Mader's theorem, since each deletion lowers the minimum
semidegree by at most one. Can we choose the vertices to form a path?

Let $g_k(m)$ be the least integer $d$ such that every $k$-strong
digraph of minimum semidegree at least $d$ contains a removable
dipath of order $m$.
Chu, Park and Ryu~\cite[Theorem~1.3]{CPR} improved Mader's
bound $g_1(m)\le2m$~\cite{M12} to $g_1(m)=m+1$.
Ma et al.~\cite[Theorem~1.1]{Ma} proved that
$g_k(m)\le15k+33m-32$.

\begin{theorem}\label{thm:paths}
In each case below there are arbitrarily large $k$-strong digraphs
$D$ such that $D-W$ is not $k$-strong for any weakly connected
set $W$ of order $m$.
\begin{enumerate}
\item For integers $c\ge0$, $k\ge4c+7$ and $m\ge2c+4$, we can take
$\delta^0(D)=2k+m-1+c$.
\item Let $s\ge3$ be an integer and let $b\ge6s-3$ and $m\ge24s-17$
be odd integers. For $k=b+s$, the digraph $D$ can be chosen to be
an oriented graph with
\[
  \delta^0(D)=\left\lfloor\frac{3k+m}{2}\right\rfloor
              +\left\lfloor\frac{s-3}{2}\right\rfloor .
\]
\end{enumerate}
\end{theorem}

\Needspace{5\baselineskip}
Part~\textup{(i)} gives $g_k(m)\ge2k+m+c$, disproving
Conjecture~\ref{conj:general}. For an integer $c\ge0$,
take $s=2c+3$ for even $k$ and $s=2c+4$ for odd $k$ in
part~\textup{(ii)}. If $k\ge14c+25$ and $m\ge48c+79$ is odd, then
$b=k-s$ is odd, $b\ge6s-3$ and $m\ge24s-17$. In this case
$\delta^0(D)$ equals the bound in Conjecture~\ref{conj:oriented} plus $c$.
Thus no fixed additive increase in either bound suffices.

\subsection{Simultaneous vertex deletion}

Mader~\cite{M17} proved that every $k$-strong digraph $D$ with
$\delta^0(D)\ge2k+m-1$ contains a nonempty subdigraph $H$ with
\begin{equation}\label{eq:degree}
 \delta^+(H)\ge m-1 \qquad\text{or}\qquad \delta^-(H)\ge m-1
\end{equation}
such that $D-v$ is $k$-strong for each $v\in V(H)$. He asked
whether a larger bound would allow several vertices of $H$ to
be deleted together.

\begin{conjecture}[{Mader~\cite[Conjecture~3]{M17}}]\label{conj:sim}
For all positive integers $k,\ell,m$, there is a least integer
$f_k(\ell,m)$ such that every $k$-strong digraph $D$ with
$\delta^0(D)\ge2k+f_k(\ell,m)$ contains a nonempty subdigraph $H$
satisfying \eqref{eq:degree} such that $D-W$ is $k$-strong for
every $W\subseteq V(H)$ with $|W|\le\ell$.
\end{conjecture}

A $k$-arc-connected digraph is \emph{critically $k$-arc-connected}
if deleting any vertex destroys $k$-arc-connectivity.
Mader conjectured that every such digraph has minimum semidegree
at most $2k-1$. We give the equivalent deletion form of this
unnumbered conjecture from the introduction of~\cite{M17}.

\begin{conjecture}[Mader~\cite{M17}]\label{conj:arc}
Every $k$-arc-connected digraph $D$ with $\delta^0(D)\ge2k$
has a vertex $v$ such that $D-v$ is $k$-arc-connected.
\end{conjecture}

We prove Conjectures~\ref{conj:sim} and~\ref{conj:arc} together.

\begin{theorem}\label{thm:sim}
Fix either $k$-strong connectivity or $k$-arc-connectivity.
Let $D$ have the chosen property and suppose that
\begin{equation}\label{eq:bound1}
 \delta^0(D)\ge m-1+k\ell+
   \max\{\lfloor k\ell/2\rfloor,\, k\ell-\ell+1\}.
\end{equation}
Then $D$ contains a nonempty induced subdigraph $H$ satisfying
\eqref{eq:degree} such that $D-W$ has the chosen property for every
$W\subseteq V(H)$ with $|W|\le\ell$. For $\ell\ge3$, the
conclusion also holds if we replace \eqref{eq:bound1} by
\begin{equation}\label{eq:bound2}
 \delta^0(D)\ge m-2+\left\lfloor\frac{3k(\ell+1)}{2}\right\rfloor .
\end{equation}
\end{theorem}

For Conjecture~\ref{conj:sim}, subtracting $2k$ from the right
sides of \eqref{eq:bound1} and \eqref{eq:bound2} gives upper bounds
on $f_k(\ell,m)$ in the respective ranges. The right side of \eqref{eq:bound1} is
at most $2k\ell+m-1$. For $k\ge2$ it equals $(2k-1)\ell+m$, since
$k\ell-\ell+1\ge\lfloor k\ell/2\rfloor$.
Section~\ref{sec:applications} gives
\[
 f_k(\ell,m)\ge m-1,\qquad f_k(1,m)=m-1,\qquad f_k(\ell,1)=0 .
\]
For Conjecture~\ref{conj:arc}, take $\ell=m=1$ in the arc case of
Theorem~\ref{thm:sim}. Then \eqref{eq:bound1} reduces to $\delta^0(D)\ge2k$,
and deleting any vertex of $H$ preserves $k$-arc-connectivity.
The construction in Section~\ref{sec:applications} gives equality
in the following bound.

\begin{corollary}\label{cor:critical}
Every critically $k$-arc-connected digraph $D$ satisfies
$\delta^0(D)\le 2k-1$. Equality is possible for every $k$.
\end{corollary}

For comparison, Mader~\cite{M86} proved that every critically
$k$-edge-connected undirected graph has minimum degree $k$.
For $k=1$, he showed that every critically strong digraph of order
at least three has at least two vertices of outdegree one~\cite{M89}.
In a strong tournament $D$ of order $n\ge4$, Savchenko~\cite{Sav}
proved that $D-v$ is strong for at least
$\min\{n,2\delta^+(D)+2\delta^-(D)-2\}$ vertices $v$.

\subsection{Deleting the arcs of a path}

Write $D-A(P)$ for the digraph obtained by deleting the arcs of $P$.
Clay and Jord\'an~\cite{CJ} proved that every
$k$-connected undirected graph with minimum degree at least $k+m-1$
contains a copy of any prescribed tree of order $m$ whose edges
can be deleted while preserving $k$-connectivity.

Chu, Park and Ryu~\cite[Conjecture~1.4]{CPR} conjectured that for
$m\ge2$ every $k$-strong digraph $D$ with
$\delta^0(D)\ge\max\{k+1,m-1\}$ contains a path $P$ of order $m$
with $D-A(P)$ $k$-strong. They settled the case $k=1$ and proved
that $2k$ suffices for $m=3$~\cite[Corollaries~1.5 and~4.2]{CPR}.
For $m=3$ we obtain the conjectured bound and count the possible
middle vertices.

\begin{theorem}\label{thm:arcs}
Let $k\ge2$ and let $D$ be a $k$-strong digraph of order $n$ with
$\delta^0(D)\ge k+1$. At least
\[
 n-\left\lfloor\frac{2n-2}{k}\right\rfloor
\]
vertices $v$ admit distinct $x,y$ such that $xvy$ is a path
and $D-\{xv,vy\}$ is $k$-strong.
\end{theorem}

The lower bound is positive since $(2n-2)/k\le n-1$.
The semidegree condition is sharp. Take the complete symmetric
digraph of order $k+1$, with both arcs between each pair of
distinct vertices. Deleting even one arc $xy$ destroys
$k$-strong connectivity, since after removing the other $k-1$
vertices there is no path from $x$ to $y$.

\section{Two constructions with the same vertex cuts}\label{sec:blocks}

Both constructions in Theorem~\ref{thm:paths} use the same cuts.
Two cuts of order $k$ per block confine any deletable weakly connected
$m$-set to one part of a block. A cut of order $k+m-1$ rules out that part.

\subsection{The blocks}

Write $k=b+s$ with $b\ge s+1$ and $s\ge2$. Take $r\ge k+m$ and
read block indices modulo $r$. For $1\le i\le r$, take sets of sizes
\[
 |Y_i|=s,\quad |Z_i|=|B_i|=b,\quad
 |A_i|=m+s-1,\quad |C_i|=m+b-1,
\]
all $5r$ sets being pairwise disjoint. Choose $h_i\in Y_i$ and put
\[
 Q=\{h_1,\ldots,h_r\},\qquad
 L_i=(Y_i\sm\{h_i\})\cup Z_i\cup A_i,\qquad
 X_i=L_i\cup B_i\cup C_i .
\]
Thus $Q,X_1,\ldots,X_r$ partition $V(D)$. Write $U\toall V$ if
all arcs from $U$ to $V$ are present.

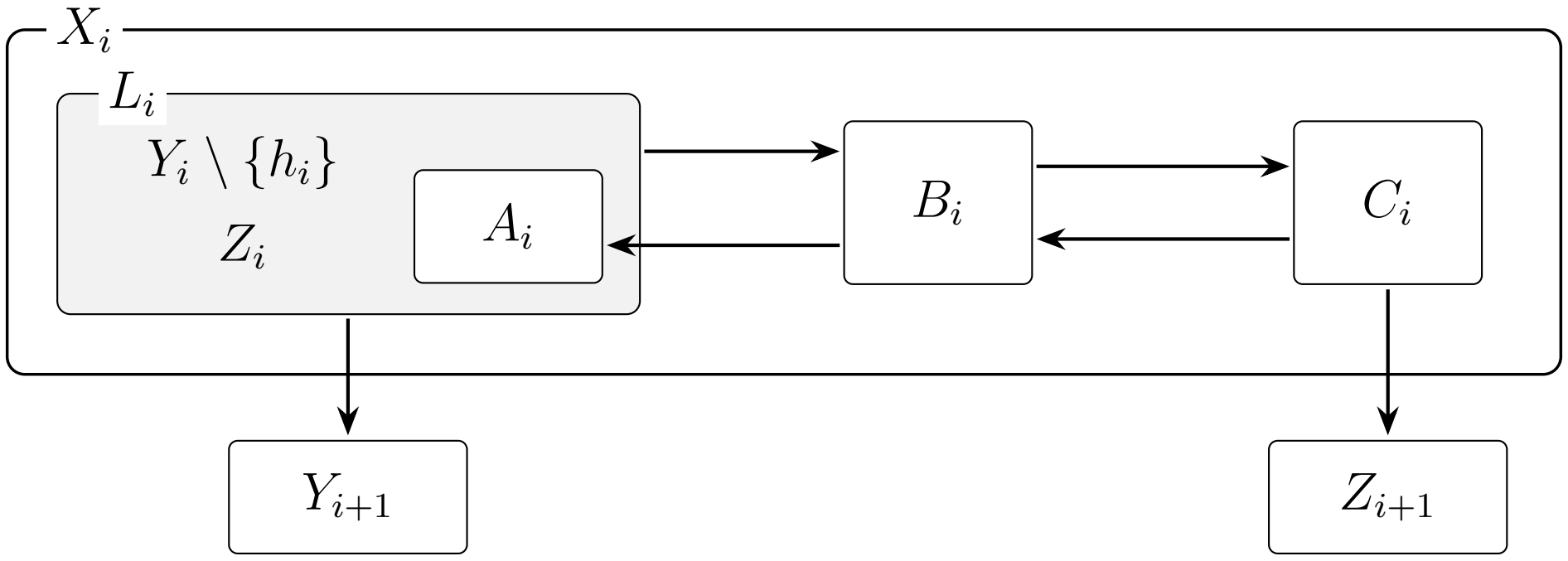
\begin{figure}[htb]
\centering
\begin{tikzpicture}[x=1cm,y=1cm,>=Stealth,
 part/.style={draw,rounded corners=2pt,minimum height=9mm,
    minimum width=15mm,inner sep=3pt,fill=white},
 link/.style={->,line width=.8pt,shorten >=1pt,shorten <=1pt}]
 \draw[rounded corners=4pt,line width=.65pt] (0,0) rectangle (12.4,2.75);
 \node[fill=white,inner sep=2pt] at (.62,2.75) {$X_i$};
 \draw[rounded corners=3pt,fill=black!5] (.4,.48) rectangle (5.05,2.24);
 \node[fill=white,inner sep=2pt] at (1,2.24) {$L_i$};
 \node at (1.88,1.69) {$Y_i\sm\{h_i\}$};
 \node at (1.88,1.02) {$Z_i$};
 \node[part] (a) at (4,1.18) {$A_i$};
 \node[part,minimum height=13mm] (b) at (7.43,1.37) {$B_i$};
 \node[part,minimum height=13mm] (c) at (11.02,1.37) {$C_i$};
 \node[part,minimum width=19mm] (y) at (2.72,-.98) {$Y_{i+1}$};
 \node[part,minimum width=19mm] (z) at (11.02,-.98) {$Z_{i+1}$};
 \draw[link] (5.05,1.78)--(6.68,1.78);
 \draw[link] (6.68,1.03)--(4.75,1.03);
 \draw[link] (8.18,1.66)--(10.27,1.66);
 \draw[link] (10.27,1.08)--(8.18,1.08);
 \draw[link] (2.72,.48)--(y);
 \draw[link] (c)--(z);
\end{tikzpicture}
\caption{Arc directions in block $X_i$. Downward arrows denote all
possible arcs in the indicated direction. Arcs from $Q$ are omitted.}\label{fig:block}
\end{figure}

Assume that $D[Q]$ is $k$-strong and that every vertex outside $Q$
has at least $k$ in-neighbors in $Q$. The arcs leaving $X_i$ are
precisely
\begin{equation}\label{eq:out}
          L_i\toall Y_{i+1},\qquad C_i\toall Z_{i+1}.
\end{equation}
No arc joins $L_i$ and $C_i$, and all arcs from $B_i$ to $L_i$
end in $A_i$ (Figure~\ref{fig:block}).

\begin{lemma}\label{lem:obstruction}
Under these assumptions, $D-W$ fails to be $k$-strong for every
weakly connected set $W$ of order $m$.
\end{lemma}

\begin{proof}
Suppose $D-W$ is $k$-strong. Let $N^+(U)$ denote the set of
vertices outside $U$ receiving an arc from $U$.

\claim{1}{$|N^+(U)\sm W|\ge k$ whenever $U\subseteq V(D)\sm Q$
and $|U|>m$.}
Otherwise delete $N^+(U)\sm W$ from $D-W$. Since $|U|>m$ and
$|Q|\ge k+m$, both $U$ and $Q$ retain a vertex, but no path leads
from $U$ to $Q$.

The arc restrictions give $N^+(U)\subseteq T$ in each row below.
All four sets $U$ have order greater than $m$, since
$|L_i|=m+b+2s-2$ and $|C_i|=m+b-1$.
\begin{center}
\begin{tabular}{@{}lll@{}}
\toprule
$U$ & $T$ & $|T|$\\
\midrule
$X_i$ & $Y_{i+1}\cup Z_{i+1}$ & $k$\\
$L_i$ & $Y_{i+1}\cup B_i$ & $k$\\
$B_i\cup C_i$ & $Z_{i+1}\cup A_i$ & $k+m-1$\\
$L_i\cup B_i$ & $Y_{i+1}\cup C_i$ & $k+m-1$\\
\bottomrule
\end{tabular}
\end{center}

\claim{2}{$W$ lies in a single $A_i$ or $C_i$.}
In the first two rows $k\le |N^+(U)\sm W|\le |T\sm W|\le k$.
Thus $W$ misses every $Y_i,Z_i,B_i$. No arc joins distinct
members of $\{A_i,C_i:1\le i\le r\}$, so weak connectivity gives
the claim.

Use the third row if $W\subseteq A_i$ and the fourth if
$W\subseteq C_i$. In either case $W\subseteq T$ and $|T\sm W|=k-1$,
contrary to Claim~1.
\end{proof}

\Needspace{8\baselineskip}
We next give sufficient conditions for the original digraph to be
$k$-strong. A matching of arcs has pairwise disjoint endpoints.

\begin{lemma}\label{lem:blocks}
Suppose also that for each $i$ the following hold.
\begin{enumerate}
\item each vertex of $L_i$ has an out-neighbor in $L_i$, and the
missing arcs from $L_i$ to $B_i$ form a matching,
\item $D[B_i]$ is $s$-strong and there is a matching of $s$ arcs
from $B_i$ to $A_i$,
\item each vertex of $B_i$ has at least $k$ out-neighbors in $C_i$,
and each vertex of $C_i$ has at least $s$ out-neighbors in $B_i$.
\end{enumerate}
Then $D$ is $k$-strong.
\end{lemma}

\begin{proof}
Delete a set $T$ of fewer than $k$ vertices. The survivors in $Q$
are mutually reachable, and each survivor outside $Q$ receives
an arc from $Q\sm T$. It remains to find paths back to $Q\sm T$.

\claim{1}{Every survivor in $X_i$ reaches $Y_{i+1}\cup Z_{i+1}$
in $D-T$.}
If some $z\in Z_{i+1}$ survives, each surviving vertex of $C_i$
reaches $z$ directly and each surviving vertex of $B_i$ reaches
$z$ through $C_i$, by \textup{(iii)}. A surviving $u\in L_i$
sends arcs to all but at most one of the $k$ vertices of
$Y_{i+1}\cup B_i$. If none of these arcs survives, $T$ consists
of exactly the $k-1$ heads of these arcs. The remaining vertex $v$
lies in $B_i$ by \eqref{eq:out}. All of $L_i$ survives. Take an
out-neighbor $u'$ of $u$ in $L_i$. Since the missing arcs form
a matching and $uv$ is missing, $uu'v$ is a path.

If $Z_{i+1}\subseteq T$, at most $s-1$ vertices elsewhere were
deleted. Thus the survivors in $B_i$ are mutually reachable and
a matching arc from $B_i$ to $A_i$ survives. Each survivor in $C_i$
can reach $B_i$, and each survivor in $L_i$ sends an arc to
$Y_{i+1}\sm T$.

\claim{2}{Every survivor reaches $Q\sm T$.}
Suppose some vertex in $X_i\sm T$ cannot reach $Q\sm T$. By
Claim~1 it reaches another such vertex in $X_{i+1}$, since it
cannot reach $h_{i+1}$. Iterating gives one in every block. The $r$ sets
$X_j\cup\{h_{j+1}\}$ are disjoint and $r>|T|$, so one is intact.
In that block $C_j$ can reach $B_j$, every vertex of $B_j$ can
reach $A_j$ by \textup{(ii)}, and $L_j\toall\{h_{j+1}\}$,
a contradiction.
\end{proof}

\Needspace{15\baselineskip}
\subsection{Allowing opposite arcs}

\begin{proof}[Proof of Theorem~\ref{thm:paths}\textup{(i)}]
Set $s=c+2$, $b=k-s$ and take any $r\ge2k+m+s-3$. Then
$m\ge2s$, $k\ge4s-1$, $b\ge3s-1$ and $r\ge k+m$.
Each vertex sends arcs to exactly the vertices in its target
set other than itself.
\begin{center}
\begin{tabular}{@{}lll@{}}
\toprule
Vertex in & Target set & Outdegree\\
\midrule
$Q$   & $V(D)$ & $|V(D)|-1$\\
$L_i$ & $L_i\cup B_i\cup Y_{i+1}$ & $2k+m+s-3$\\
$B_i$ & $A_i\cup B_i\cup C_i$ & $2k+2m-s-3$\\
$C_i$ & $B_i\cup C_i\cup Z_{i+1}$ & $3k+m-3s-2$\\
\bottomrule
\end{tabular}
\end{center}

The digraphs on $Q,L_i,B_i$ are complete symmetric, and
$L_i\toall B_i$. Since $|A_i|\ge s$, $|C_i|\ge k$ and $b\ge s+1$,
the required matching and all degree conditions in
Lemma~\ref{lem:blocks} hold. Hence $D$ is $k$-strong and
Lemma~\ref{lem:obstruction} rules out $W$.

Subtracting the outdegree on $L_i$ from the last two entries
gives $m-2s\ge0$ and $k-4s+1\ge0$. Each vertex outside $Q$
receives $r$ arcs from $Q$, and $h_i$ receives arcs from
$Q\sm\{h_i\}$ and $L_{i-1}$. Thus
$\delta^0(D)=2k+m+s-3=2k+m-1+c$.
\end{proof}

\subsection{Excluding opposite arcs}

Use the following tournament on $a$ cyclically ordered vertices.
Each vertex sends arcs to the next
$\lfloor(a-1)/2\rfloor$ vertices. For even $a$, direct the antipodal
pairs from the first half of the order to the second. After fewer than
$\lfloor(a-1)/2\rfloor$ deletions, consecutive survivors are at most
$\lfloor(a-1)/2\rfloor$ steps apart. They therefore form a directed
cycle in cyclic order.

\begin{proof}[Proof of Theorem~\ref{thm:paths}\textup{(ii)}]
Each vertex of $C_i$ will send $t=2s-1$ arcs to $B_i$. Then
$b\ge3t$, $m\ge12t-5$, $|C_i|=m+b-1$ is odd and $|L_i|=|C_i|+t$
is even. The required semidegree is
\[
 d=k+\frac{|L_i|}{2}-1
   =\frac{m+3b+4s-4}{2}
   =\left\lfloor\frac{3k+m}{2}\right\rfloor+
     \left\lfloor\frac{s-3}{2}\right\rfloor .
\]

\Needspace{5\baselineskip}
Choose any odd $r\ge2d+1\ge k+m$. Use the tournament above on
each of $Q,L_i,B_i,C_i$. Since $|A_i|,|L_i|/2\ge3t$, we may put $3t$ distinct vertices
$a_0,\ldots,a_{3t-1}$ of $A_i$ in the first half of $L_i$. Add the arcs in \eqref{eq:out}.
Of the pairs between $Q$ and its complement, only those from
$L_i$ to $h_{i+1}$ have been oriented. Direct all remaining pairs
away from $Q$.

List $B_i$ as $v_0,\ldots,v_{b-1}$. Direct all pairs from $L_i$
to $B_i$ except for the matching $v_ja_j$ for $0\le j<3t$.
List $C_i$ as $z_0,\ldots,z_{|C_i|-1}$. Give $z_j$ the out-neighbors
\[
             v_{jt},v_{jt+1},\ldots,v_{jt+t-1}
             \qquad\text{in }B_i\quad\text{(indices modulo $b$)}.
\]
Direct all remaining pairs between $B_i$ and $C_i$ towards $C_i$.
There are no other arcs.

\claim{1}{The vertices of $Q,L_i,C_i$ have both degrees at least
$d$, with outdegree exactly $d$ on $C_i$.}
The tournament on $Q$ gives both degrees at least $d$. Each vertex
outside $Q$ receives at least $r-1$ arcs from $Q$. In $L_i$ every
vertex has at least $|L_i|/2-1$ out-neighbors, and each $a_j$ has
one more, compensating for the missing arc $a_jv_j$. Thus the
outdegree on $L_i$ is at least $|L_i|/2-1+b+s=d$. On $C_i$ it is
$(|C_i|-1)/2+b+t=d$.

\claim{2}{Each vertex of $B_i$ has outdegree at least $d$ and
at least $k$ out-neighbors in $C_i$.}
Let $u_j$ count the arcs from $C_i$ to $v_j$ and put
$\varepsilon_j=\mathbf1_{\{j<3t\}}$. Then
\[
 d^+(v_j)=\frac{b-1}{2}+|C_i|-u_j+\varepsilon_j
          =d+p-u_j+\varepsilon_j,\qquad p=\frac{m-4s+1}{2}.
\]
The heads of the $t|C_i|$ arcs from $C_i$ run cyclically through
$B_i$, starting at $v_0$. Since $m\ge12t-5$, we have $p\ge t$ and
$3(p+1-t)-(m-1)=(m-12t+5)/2\ge0$. Hence
\[
 t|C_i|=tb+t(m-1)\le tb+3t(p+1-t)\le bp+3t,
\]
where the last inequality uses $b\ge3t$. Each head occurs at most $p$ times in the first $bp$ positions.
Any excess uses only $v_0,\ldots,v_{3t-1}$, each at most once. Thus $u_j\le p+\varepsilon_j$, and
\[
 |C_i|-u_j\ge |C_i|-p-1=b+(m+4s-5)/2\ge k .
\]

Since $(r-1)/2\ge d\ge k$ and $(b-1)/2\ge s$, the tournaments on
$Q$ and $B_i$ are $k$-strong and $s$-strong, respectively.
The $3t$ exceptional pairs form a matching and $t\ge s$.
Both block lemmas apply, and the degree counts give $\delta^0(D)=d$.
\end{proof}

The order is $r(1+|L_i|+b+|C_i|)$. The following examples attain
the respective conjectured bounds.
\begin{center}
\begin{tabular}{@{}lrrrrrrr@{}}
\toprule
Theorem~\ref{thm:paths} & $s$ & $b$ & $k$ & $m$ & $r$ & $|V(D)|$ & $\delta^0(D)$\\
\midrule
\textup{(i)}, $c=0$ & 2 & 5 & 7 & 4 & 17 & 425 & 17\\
\textup{(ii)} & 3 & 15 & 18 & 55 & 109 & $17\,331$ & 54\\
\bottomrule
\end{tabular}
\end{center}
\noindent The first example contains opposite arcs. The second is oriented
and meets the bound $54$ in Conjecture~\ref{conj:oriented}, whereas
Conjecture~\ref{conj:general} requires $2k+m-1=90$ for the same $k,m$.

\Needspace{19\baselineskip}
\section{Simultaneous vertex deletion}\label{sec:applications}

We prove Theorem~\ref{thm:sim} by assigning separate costs to the
vertices and arcs of a cut.

\subsection{A weighted cut lemma}

Let $V=V(D)$ with $|V|\ge2$. Assign positive real weights to the
vertices and nonnegative real costs to the arcs. For disjoint
$P,N\subseteq V$, put
\[
 S(P,N)=V\sm(P\cup N),\qquad h(P,N)=w(S(P,N))+a(P,N),
\]
where $w(S)$ is the total weight of $S$ and $a(P,N)$ is the total
cost of the arcs from $P$ to $N$. Thus $h$ charges for deleting
the \emph{separator} $S(P,N)$ and all remaining arcs from $P$ to $N$.

A pair is \emph{proper} if both sides are nonempty. Let $\rho$ be
the minimum cost of a proper pair. A proper pair of cost $\rho$
is \emph{tight}. Let $J$ be the union of the separators of all
tight pairs.

\begin{lemma}\label{lem:mixed}
Some tight pair $(P,N)$ satisfies
\[
            \min\{w(P\cap J),w(N\cap J)\}\le\rho .
\]
\end{lemma}

We prove the lemma in Section~\ref{sec:fragment}. To recover
Mader's fragment theorem~\cite{M17}, suppose $D$ is strong and
$xy$ is a missing arc with $x\ne y$. Give every vertex weight one
and every arc cost $|V|+1$. Since $(\{x\},\{y\})$ costs $|V|-2$,
no tight pair pays for an arc. Conversely, after deleting a minimum
vertex separator, a sink strong component and the other remaining
vertices give a proper pair with no forward arc. Hence $\rho$ is
the vertex connectivity and $J$ is the union of all minimum vertex
separators. Indeed, $v\in J$ if and only if $D-v$ fails to be $\rho$-strong.
For one direction remove $v$ from a minimum separator containing
it. For the other, add $v$ to a separator of size at most $\rho-1$
in $D-v$, which has at least $\rho+1$ vertices.

\subsection{Weights for simultaneous deletion}

We allow weight $q$ for $W$ and cost $(k-1)q$ for a cut in $D-W$.
With $q=\ell$ we retain only vertices of weight one.
With $q=\ell+1$ we may also retain one vertex of weight two.
In either case equality $w(W)=q$ requires a further condition.

\Needspace{11\baselineskip}
\begin{lemma}\label{lem:weights}
Fix one of the two connectivity properties in Theorem~\ref{thm:sim}
and let $D$ have this property. Let $q\ge\ell$ be an integer, put $r=kq$,
and suppose $|V(D)|\ge k+\ell+1$. There are positive integer
weights $w$, a nonempty set $F\subseteq V(D)$ and a set $J_r\subseteq V(D)$
with the following properties, after possibly reversing all arcs.
\begin{enumerate}
\item At most $r$ vertices outside $F$ receive an arc from $F$.
\item $w(F\cap J_r)\le r$, and every vertex outside $J_r$ has weight one.
\item If $W\subseteq F$, $|W|\le\ell$ and
\begin{equation}\label{eq:test}
 w(W)<q\qquad\text{or}\qquad
 \bigl(w(W)=q\ \text{and}\ W\not\subseteq J_r\bigr),
\end{equation}
then $D-W$ satisfies the same connectivity requirement as $D$.
\end{enumerate}
\end{lemma}

\begin{proof}
Let $e(P,N)$ count the arcs from $P$ to $N$. Choose positive integer
weights subject to the following bounds and cut constraints.
\begin{center}
\begin{tabular}{@{}lcc@{}}
\toprule
Requirement & Cost per arc & Maximum vertex weight\\
\midrule
$k$-strong & $r+1$ & $q$\\
$k$-arc-connected & $q$ & $r$\\
\bottomrule
\end{tabular}
\end{center}
\begin{equation}\label{eq:feasible}
              h(P,N)\ge r\qquad\text{for every proper pair }(P,N).
\end{equation}

\claim{1}{We can choose feasible weights so that every vertex of weight
at least two lies in the separator of a proper pair of cost $r$.}
Start at the maximum weights. In the vertex case, a single forward
arc costs more than $r$. If there is none, deleting $S(P,N)$
destroys strong connectivity, so $|S(P,N)|\ge k$. In the arc
case a nonempty separator costs at least $r$. For an empty
separator, $P,N$ partition $V$, so $e(P,N)\ge k$. Thus the
initial weights satisfy \eqref{eq:feasible}.

Lower one weight at a time by one while preserving positivity
and \eqref{eq:feasible}. The sum decreases, so this process stops.
Let $J_r$ be the union of the separators of proper pairs of
cost $r$. If $v\notin J_r$, each proper pair with $v$ in its
separator costs at least $r+1$ by integrality. No other cost
changes when $w(v)$ decreases, so $w(v)=1$.

If $\rho>r$, take $F=V$ since $J_r=\varnothing$. Otherwise
$\rho=r$ and $J_r=J$. By Lemma~\ref{lem:mixed} a tight pair has
a side $F$ with $w(F\cap J_r)\le r$. Reversing all arcs exchanges
the two sides and preserves costs and separators. Write the pair
as $(F,N)$ in the resulting direction. Each external out-neighbor
of $F$ lies in $S=S(F,N)$ or is the head of an arc from $F$ to $N$. Hence
\[
         |N^+(F)|\le |S|+e(F,N)\le w(S)+a(F,N)=r .
\]
This proves \textup{(i)} and \textup{(ii)}.

\claim{2}{If $|W|\le\ell$, $w(W)\le q$ and $D-W$ loses the chosen
property, then $w(W)=q$ and $W\subseteq J_r$.}
Since $|V|\ge k+\ell+1$, at least $k+1$ vertices remain.
In the vertex case, deleting a
further set $T$ of at most $k-1$ vertices leaves a digraph that
is not strong. Let $P$ be a sink strong component and $N$ the
other remaining vertices. Then
\[
       S(P,N)=W\cup T,\qquad h(P,N)=w(W)+w(T)\le w(W)+(k-1)q .
\]
In the arc case, take a nontrivial partition $(P,N)$ of $V\sm W$
with at most $k-1$ arcs from $P$ to $N$. These arcs are the same
in $D$ and in $D-W$, so
\[
       S(P,N)=W,\qquad h(P,N)=w(W)+q e(P,N)\le w(W)+(k-1)q .
\]
In both cases the pair is proper and
\[
            r\le h(P,N)\le w(W)+(k-1)q\le kq=r .
\]
Thus $w(W)=q$ and $W\subseteq S(P,N)\subseteq J_r$, proving
the claim. This excludes failure under \eqref{eq:test}.
Reversal preserves both properties after any vertex deletion.
\end{proof}

\subsection{Choosing the induced subdigraph}

\begin{proof}[Proof of Theorem~\ref{thm:sim}]
Set $d=\delta^0(D)$. Take $q=\ell$ in \eqref{eq:bound1} and
$q=\ell+1$ in \eqref{eq:bound2}, and put $r=kq$. In the first
case $r-\ell+1\ge1$, and in the second $r\ge4$ gives
$\lfloor3r/2\rfloor\ge r+2$. Hence
$d\ge r+1\ge k+\ell$ and $|V(D)|\ge k+\ell+1$.

Apply Lemma~\ref{lem:weights}, reversing $D$ if necessary.
Let $B=\{v\in F:w(v)\ge2\}$ and $b=|B|$. Since $B\subseteq J_r$,
\begin{equation}\label{eq:charge}
  2b+\sum_{v\in B}(w(v)-2)+|(F\cap J_r)\sm B|
       =w(F\cap J_r)\le r .
\end{equation}
Each vertex of $F$ has at least $d-r$ out-neighbors in $F$.
Omitting $p\le d-r-m+1$ vertices from $F$ leaves a set $U$ with
\[
 |U|\ge d-r+1-p\ge m,\qquad \delta^+(D[U])\ge d-r-p\ge m-1.
\]
It remains to ensure \eqref{eq:test} for every $W\subseteq U$ of
size at most $\ell$. Then $H=D[U]$ works, with the indegree bound
if we reversed $D$.

\claim{1}{For $q=\ell$ we can omit at most
$\max\{\lfloor r/2\rfloor,r-\ell+1\}$ vertices.}
Omit $B$. If more than $\ell-1$ vertices of $F\cap J_r$ remain,
omit just enough of them to leave $\ell-1$. By \eqref{eq:charge} and \eqref{eq:bound1},
\[
\begin{aligned}
 p&\le b+\max\{0,r-2b-\ell+1\}=\max\{b,r-b-\ell+1\}\\
  &\le\max\{\lfloor r/2\rfloor,r-\ell+1\}\le d-r-m+1 .
\end{aligned}
\]
All retained vertices have weight one, and any $\ell$ of them
include a vertex outside $J_r$.

\claim{2}{For $q=\ell+1$ and $\ell\ge3$ we can omit at most
$\lfloor r/2\rfloor-1$ vertices.}
This many omissions are allowed by \eqref{eq:bound2}. If
$b<\lfloor r/2\rfloor$, omit $B$. Then $w(W)=|W|\le\ell<q$.
Otherwise $b=\lfloor r/2\rfloor\ge2$, and \eqref{eq:charge} gives
\[
 \sum_{v\in B}(w(v)-2)+|(F\cap J_r)\sm B|\le r-2b\le1 .
\]
At most one vertex of $B$ has weight greater than two, and at
most one vertex of $F\sm B$ lies in $J_r$. Keep a vertex $y\in B$
of weight two and omit $B\sm\{y\}$. Now $w(W)\le |W|+1\le q$.
Equality with $q$ forces $y\in W$ and $|W\sm\{y\}|=\ell-1\ge2$,
so $W$ contains a vertex outside $J_r$. This proves \eqref{eq:test}.
\end{proof}

\subsection{Sharpness}

Take three disjoint complete symmetric digraphs of order $2k+m-1$
in cyclic order. In each block $i$ choose disjoint $k$-sets $I_i,O_i$.
The only arcs between blocks are matchings of size $k$ from
$O_i$ to $I_{i+1}$, with indices modulo three.

Each vertex gains at most one external arc, so $\delta^0=2k+m-2$.
Fewer than $k$ vertex deletions leave each block nonempty and at
least one arc of each matching intact. Hence the digraph is
$k$-strong. It is also $k$-arc-connected. A cut splitting a block
into two nonempty sets of sizes $u,v$ has at least
$uv\ge u+v-1=2k+m-2$ forward arcs. Every nontrivial cut respecting
the blocks contains an entire forward matching.

If $|W|\le m$ and $W$ meets a matching endpoint, some block has
at most $k-1$ outgoing arcs after deletion. Each block retains
at least $2k-1$ vertices, so $k$-arc-connectivity fails. Deleting
the tails of those outgoing arcs leaves at least $k$ vertices
in the block with no path out. Thus $k$-strong connectivity also fails.

Avoiding the matching endpoints leaves three sets of size $m-1$
with no arcs between them. They contain no path of order $m$.
Any $H$ as in Theorem~\ref{thm:sim} must avoid all the endpoints,
since $\ell\ge1$. For $m\ge2$ each remaining vertex has both
degrees at most $m-2$ in the remaining digraph. For $m=1$ none remains. This proves
\[
        f_k(\ell,m)\ge m-1,\qquad g_k(m)\ge2k+m-1 .
\]
Together with Theorem~\ref{thm:sim}, this establishes the existence
of $f_k(\ell,m)$. Taking $\ell=1$ in \eqref{eq:bound1} gives
$f_k(1,m)=m-1$. For $m=1$ a single deletable vertex suffices
for every $\ell$, so $f_k(\ell,1)=0$. In the arc case,
\eqref{eq:bound1} with $\ell=m=1$ gives a deletable vertex at
minimum semidegree $2k$. For $m=1$ every vertex in the construction
is a matching endpoint. This proves Corollary~\ref{cor:critical},
including equality for every $k$.

\subsection{Removable paths and trees}

Replacing each edge of a graph $G$ by two opposite arcs gives a
symmetric digraph $D$ with $\delta^0(D)=\delta(G)$. For $k\ge2$,
$D-W$ is $k$-strong exactly when $G-W$ is $k$-connected.
Thus the following minimum degree bounds also apply to symmetric digraphs.

In a $k$-connected graph, minimum degree $\lfloor3k/2\rfloor$
suffices to delete a vertex and preserve $k$-connectivity
\cite{CKL}. Fujita and Kawarabayashi~\cite{FK} obtained
$\lfloor3k/2\rfloor+2$ for deleting both ends of an edge.
Mader~\cite{M10} proved that $\lfloor3k/2\rfloor+m-1$ suffices
for deleting the vertices of a path of order $m$.
For bipartite graphs, Luo, Tian and Wu~\cite{LTW} obtained $k+m$.
For triangle-free graphs, Fujita~\cite{Fuj} obtained
$k+\lceil(m+1)/2\rceil$ for $k\ge2$. Ma et al.~\cite{MaTri}
proved the bound $k+\lceil m/2\rceil$ for all $k\ge1$.

Mader~\cite{M10} conjectured that his path bound suffices for
every prescribed tree of order $m$. Diwan and Tholiya~\cite{DT}
proved the case $k=1$ (counting a single vertex as connected),
and Hong and Liu~\cite{HL} proved the cases $k=2,3$.
For general $k$, Liu, Ying and Hong~\cite{LYH} obtained
$3k+4m-6$. Ma et al.~\cite{MaLeaf} proved Mader's bound for
paths with one additional leaf. Liu and Ning~\cite[Theorem~1.1]{LN}
proved it for all trees and $k\ge2$.

For strong digraphs of minimum semidegree at least $m+1$,
Tian et al.~\cite[Theorems~4.2 and~4.4]{TLXM} proved that one can
delete an in-star or an out-star of order $m$ and retain strong
connectivity. They also treated three orientations of double stars,
guaranteeing one of the three for each prescribed pair of leaf counts.

\begin{corollary}\label{cor:tree}
Let $\ell\ge m$ and suppose $D$ satisfies the hypotheses of
Theorem~\ref{thm:sim} under either applicable bound. Every rooted
tree of order $m$ has a copy in $D$ directed away from the root
or towards it such that deleting any subset of its vertices
preserves the chosen connectivity. In particular, minimum
semidegree $2km+m-1$ suffices for either property, and $2km$
suffices for $k\ge2$.
\end{corollary}

\begin{proof}
If $\delta^+(H)\ge m-1$, embed the root anywhere in $H$ and
each child at an unused out-neighbor of its parent. At most $m-2$
out-neighbors are already used at each step. Reverse all arcs
in the indegree case. The deletion assertion follows from
$\ell\ge m$. For the numerical bounds take $\ell=m$ in \eqref{eq:bound1}.
\end{proof}

Rooting a path at an end gives $g_k(m)\le2k+f_k(\ell,m)$ for
$\ell\ge m$. The lower bound above and~\cite[Theorem~1.3]{CPR}
give $g_1(m)=m+1$. Corollary~\ref{cor:tree} and~\cite{Ma} give
\begin{equation}\label{eq:g}
          g_k(m)\le\min\{2km,\,15k+33m-32\}\qquad(k\ge2).
\end{equation}
For instance, \eqref{eq:bound2} with $\ell=m=4$ improves the
bound $g_7(4)\le56$ to $54$. Theorem~\ref{thm:paths}\textup{(i)}
gives $g_7(4)\ge18$ and, more generally,
\[
 f_k(\ell,m)\ge m+c\quad
 \text{for } c\in\mathbb Z_{\ge0},\quad
 k\ge4c+7,\quad \ell\ge m\ge2c+4 .
\]

\Needspace{15\baselineskip}
\section{Minimum cuts with vertex weights and arc costs}\label{sec:fragment}

We prove Lemma~\ref{lem:mixed} by bounding the weight that tight
separators cover on a family of disjoint sides. If $\rho=0$, positive
vertex weights force $J=\varnothing$, so assume $\rho>0$.

\subsection{Intersecting cuts}

Call the first and second sides of a tight pair \emph{positive}
and \emph{negative}, respectively. For a fixed pair $(A,A')$
write $S_A=S(A,A')$. The same $A$ may have several opposite sides.

We use the set-pair operations of Frank and Jord\'an~\cite{FJ}
and allow an empty side in the result. For tight pairs $(A,A')$ and $(C,C')$,
\begin{equation}\label{eq:uncross}
 h(A\cap C,A'\cup C')+h(A\cup C,A'\cap C')\le2\rho .
\end{equation}
Indeed, the new separators $S_1,S_2$, in this order, satisfy
\[
 \mathbf1_{S_1}+\mathbf1_{S_2}
 =2-\mathbf1_A-\mathbf1_C-\mathbf1_{A'}-\mathbf1_{C'}
 =\mathbf1_{S_A}+\mathbf1_{S_C}.
\]
Every arc charged on the left of \eqref{eq:uncross} is charged by
at least one original pair. An arc charged twice goes from
$A\cap C$ to $A'\cap C'$ and is charged by both. The arc costs
are nonnegative.

Suppose $A\cap C\ne\varnothing$. The first new pair is proper,
so the second costs at most $\rho$. Thus
\begin{equation}\label{eq:proper}
 \begin{aligned}
 A'\cap C'\ne\varnothing &\ \Longrightarrow\
   \text{both new pairs are tight},\\
 A'\cap C'=\varnothing &\ \Longrightarrow\
   w(V\sm(A\cup C))\le\rho .
 \end{aligned}
\end{equation}
In the second case $h(A\cup C,\varnothing)=w(V\sm(A\cup C))$.

Since $S_1$ is the disjoint union of $S_A\sm C'$ and $A\cap S_C$,
\[
\begin{aligned}
 \rho&\le h(A\cap C,A'\cup C')\\
 &\le w(S_A)-w(S_A\cap C')+w(A\cap S_C)
                 +a(A,A')+a(A\cap C,C').
\end{aligned}
\]
Subtracting $h(A,A')=\rho$ yields
\begin{equation}\label{eq:transfer}
 w(S_A\cap C')\le w(A\cap S_C)+a(A\cap C,C').
\end{equation}

\subsection{Separators meeting a minimal side}

Suppose, for a contradiction, that every side $F$ of every tight
pair satisfies
\begin{equation}\label{eq:heavy}
                  w(F)\ge w(F\cap J)>\rho .
\end{equation}
A side is \emph{minimal} if it is inclusion-minimal among all sides
of its sign. Reversing the arcs and retaining their costs exchanges
the signs and leaves $J$ unchanged.

In at least one direction there are two disjoint positive sides.
Indeed, take a tight pair $(B,B')$ with $B$ minimal and choose
$x\in B\cap J$ by \eqref{eq:heavy}. Some tight pair $(C,C')$ has
$x\in S_C$. If $B$ meets $C$, then $B\cap C$ is a proper subset
of $B$ since it misses $x$. Minimality and \eqref{eq:proper} give
$B'\cap C'=\varnothing$, as required after reversal.

In either direction call a tight pair $(A,A')$ a candidate if
some positive side in that direction misses $A$. Among candidates
in both directions, prefer one with $A'$ minimal among \emph{all}
negative sides in its direction. Subject to this preference,
minimize $|A'|$. Thus if $A'$ is not minimal, no candidate has
a minimal negative side and $|A'|$ is least among all candidates.

Fix this direction and pair, and put
\[
 \cB=\{U: U\text{ is a positive side disjoint from }A\}.
\]
If two members of $\cB$ intersect, the complement of their union
contains $A$ and has weight greater than $\rho$. By \eqref{eq:proper}
both new pairs are tight for any choice of opposite sides. Thus
$\cB$ contains the intersection and union of any two intersecting
members. Its minimal members $B_1,\ldots,B_t$ are pairwise disjoint
and $t\ge1$. Each $B_i$ is a minimal positive side, since every
subset of $B_i$ misses $A$.

\begin{lemma}\label{lem:local}
If $x\in B_i\sm S_A$ and a tight pair $(C,C')$ has $x\in S_C$,
then $C\in\cB$.
\end{lemma}

\begin{proof}
Write $B=B_i$ and fix a tight pair $(B,B')$. We have
$x\in A'$ since $x\in B\sm S_A$ and $A\cap B=\varnothing$.

\claim{1}{$B\cap C=\varnothing$.}
Suppose otherwise. As $x\notin C$, minimality of $B$ and
\eqref{eq:proper} give $B'\cap C'=\varnothing$. Also $C$ must
meet $A$, for otherwise $B\cap C\in\cB$.

In the reverse digraph $(B',B)$ is a candidate witnessed by $C'$,
with minimal negative side $B$. Our preference forces $A'$ to be
minimal. If $A'\cap C'\ne\varnothing$, then \eqref{eq:proper}
applied to $A,C$ makes $A'\cap C'$ a negative side properly
contained in $A'$, since it misses $x$. Hence $A'\cap C'=\varnothing$.

Now $C'$ misses $A'$ and $B'$. Since $A\cap B=\varnothing$,
we have $C'\subseteq S_A\cup S_B$. Applying \eqref{eq:transfer}
to $A,C$ and $B,C$ gives
\[
\begin{aligned}
 w(C')&\le w(S_A\cap C')+w(S_B\cap C')\\
      &\le w(A\cap S_C)+w(B\cap S_C)
             +a(A\cap C,C')+a(B\cap C,C')\\
      &\le w(S_C)+a(C,C')=\rho .
\end{aligned}
\]
The two vertex sets are disjoint, as are the two sets of arc tails. This contradicts \eqref{eq:heavy} for $C'$.

\claim{2}{$A\cap C=\varnothing$.}
Otherwise $A\cup C$ misses $B$ by Claim~1. Since $w(B)>\rho$,
\eqref{eq:proper} gives a tight pair $(A\cup C,A'\cap C')$.
This is a candidate witnessed by $B$. Its negative side misses
$x\in A'$, so $A'$ was not minimal and the new candidate
contradicts the choice of $|A'|$.
\end{proof}

\subsection{Counting the covered vertices}

For each $U\in\cB$ put
\[
 N_U=\bigcap\{N:(U,N)\text{ is tight}\},\qquad
 \widehat S_U=S(U,N_U).
\]
If $(U,N_1)$ and $(U,N_2)$ are tight, so is $(U,N_1\cap N_2)$
by \eqref{eq:proper}, since $w(V\sm U)\ge w(A)>\rho$.
Finite iteration gives $N_U\ne\varnothing$ and $h(U,N_U)=\rho$.
Thus $\widehat S_U$ is the largest separator of a tight pair with
first side $U$.

For intersecting $U,W\in\cB$, apply \eqref{eq:uncross} to
$(U,N_U)$ and $(W,N_W)$. Both new pairs are tight, and the
indicator identity shows that their separators have the same union
as the original ones. Passing to the largest separators gives
\begin{equation}\label{eq:cover}
 \widehat S_U\cup\widehat S_W
 \subseteq \widehat S_{U\cap W}\cup\widehat S_{U\cup W}.
\end{equation}
If $U\subseteq W$, the tight pair $(W,N_U\cap N_W)$ has a
separator containing $\widehat S_U\sm W$. Hence
\begin{equation}\label{eq:nested}
             U\subseteq W\quad\Longrightarrow\quad
             \widehat S_U\sm W\subseteq\widehat S_W .
\end{equation}

\Needspace{7\baselineskip}
\begin{lemma}\label{lem:siblings}
For pairwise disjoint $R_1,\ldots,R_j\in\cB$, where $j\ge1$, put
$R=\bigcup_{i=1}^jR_i$. Then
\[
             \sum_{i=1}^j w(\widehat S_{R_i}\cap R)\le(j-1)\rho .
\]
\end{lemma}

\begin{proof}
Put $N=\bigcap_i N_{R_i}$. A vertex of $V\sm R$ lies outside $N$ precisely when it lies in some $\widehat S_{R_i}$. Since the sets
of arc tails are disjoint,
\[
 S(R,N)=\bigcup_i(\widehat S_{R_i}\sm R),\qquad
 a(R,N)=\sum_i a(R_i,N)\le\sum_i a(R_i,N_{R_i}).
\]
If $N\ne\varnothing$, then $h(R,N)\ge\rho$ by minimality.
Otherwise
$h(R,N)=w(V\sm R)\ge w(A)>\rho$. In either case
\[
\begin{aligned}
 \rho\le h(R,N)
 &\le\sum_i\bigl(w(\widehat S_{R_i}\sm R)+a(R_i,N_{R_i})\bigr)\\
 &=j\rho-\sum_i w(\widehat S_{R_i}\cap R).
\end{aligned}
\]
This proves the assertion.
\end{proof}

\begin{proof}[Proof of Lemma~\ref{lem:mixed}]
Under \eqref{eq:heavy}, put
\[
                 E=\bigcup_{i=1}^t\bigl((B_i\cap J)\sm S_A\bigr).
\]
Since the $B_i$ are disjoint and $w(S_A)\le\rho$,
\begin{equation}\label{eq:excess}
        w(E)\ge\sum_{i=1}^t w(B_i\cap J)-w(S_A)>(t-1)\rho .
\end{equation}
For $x\in E$, choose a tight pair $(C,C')$ with $x\in S_C$.
Lemma~\ref{lem:local} gives $C\in\cB$, so $x\in\widehat S_C$.

\claim{1}{Some laminar subfamily $\cL$ of $\cB$ contains all $B_i$
and satisfies $E\subseteq\bigcup_{U\in\cL}\widehat S_U$.}
Among subfamilies containing all $B_i$ and covering $E$ by their
separators, choose one of minimum size, then maximize
$\sum_{U\in\cL}|U|^2$. The family $\cB$ itself qualifies.

Suppose $U,W\in\cL$ intersect and neither contains the other.
Neither is a $B_i$, since $U\cap W\in\cB$. Replace $U,W$ by
$U\cap W,U\cup W$. Both belong to $\cB$, and \eqref{eq:cover}
preserves coverage. A duplicate would reduce the size of $\cL$.
Otherwise the sum of squares increases by
$2|U\sm W|\,|W\sm U|>0$. Both are impossible, so any two members
are nested or disjoint.

\claim{2}{The separators of $\cL$ cover weight at most $(t-1)\rho$
on $\bigcup_i B_i$.}
Order $\cL$ by inclusion and add a root above its maximal members.
The strict supersets of each member form a chain, so it has a
unique parent. The leaves are precisely $B_1,\ldots,B_t$ since
every member of $\cB$ contains a $B_i$.

Take $x\in B_i\cap\widehat S_U$ with $U\in\cL$. Since $x\notin U$,
laminarity and minimality of $B_i$ imply $B_i\cap U=\varnothing$.
Their lowest common ancestor has distinct children $R_1,R_2$
with $B_i\subseteq R_1$ and $U\subseteq R_2$. As $x\notin R_2$,
\eqref{eq:nested} gives $x\in R_1\cap\widehat S_{R_2}$.

At each internal node $v$, apply Lemma~\ref{lem:siblings} to its
$j_v$ disjoint children. This counts each covered vertex at least
once. Including the added root, we obtain
\[
 w\left(\left(\bigcup_i B_i\right)\cap
          \left(\bigcup_{U\in\cL}\widehat S_U\right)\right)
 \le \sum_{v\ \mathrm{internal}}(j_v-1)\rho=(t-1)\rho .
\]
Indeed, $\sum_v j_v$ counts the edges of a tree with $t$ leaves.
This identity also holds for $t=1$.

By Claim~1 the set counted in Claim~2 contains $E$, contradicting
\eqref{eq:excess}.
\end{proof}

\Needspace{15\baselineskip}
\section{Deleting path arcs}\label{sec:arcs}

For a path of order three, the two arcs can be deleted together
if each can be deleted separately. We use this observation to
count possible middle vertices.

\subsection{Paths of order three}

Call an arc \emph{essential} if deleting it destroys $k$-strong
connectivity and \emph{free} otherwise. An \emph{anti-directed
trail} is a closed walk of positive even length using distinct
arcs, possibly against their direction. At each visit both
incident arcs enter the vertex (a sink) or both leave it
(a source). A vertex may occur in both roles.

By Mader's theorem~\cite{M85}, in the form of
\cite[Theorem~5.6.11]{BG}, every anti-directed trail in a
$k$-strong digraph $D$ contains a free arc, a source of outdegree
$k$ in $D$, or a sink of indegree $k$ in $D$. For a related
forest lemma for minimally $k$-strong digraphs, see
He~\cite[Lemma~3.5]{He}.

\begin{proof}[Proof of Theorem~\ref{thm:arcs}]
Form a bipartite graph $F$ with two copies $v^+,v^-$ of each
vertex and one edge $x^+y^-$ for each essential arc $xy$. A cycle
in $F$ projects to an anti-directed trail in $D$. Both arcs leave
each plus copy and enter each minus copy. Even if both copies of
a vertex occur, the arcs are distinct. Since all are essential and
$\delta^0(D)\ge k+1$, Mader's theorem excludes such a trail.
Thus $F$ is a forest.

\claim{1}{If $xv$ and $vy$ are free and $x\ne y$, then
$D-\{xv,vy\}$ is $k$-strong.}
Otherwise, after fewer than $k$ vertex deletions there is a
nontrivial partition with no arc from the first part to the
second. Restoring either arc makes the remaining digraph strong,
since the other arc is free. Thus both arcs must go from the
first part to the second, putting $v$ in both parts.

\claim{2}{For each $v$ that cannot be a middle vertex, the
nonisolated copies of $v$ contribute at least $k$ to the sum
of $d_F(z)-1$.}
If all arcs leaving or all arcs entering $v$ are essential, one
copy has degree at least $k+1$. Otherwise let $I$ and $O$ be
the nonempty sets of free in- and out-neighbors of $v$.
By Claim~1, $x=y$ for every $(x,y)\in I\times O$. Thus $I=O$
is a singleton. Both copies have degree at least $k$, contributing
at least $2(k-1)\ge k$.

Let $b$ count the vertices that cannot be middle vertices. Distinct
vertices use disjoint pairs of copies. A nontrivial tree component
of order $a$ contributes $2(a-1)-a=a-2$. Since $F$ has $2n$ vertices,
\[
       kb\le\sum_{z:\,d_F(z)>0}(d_F(z)-1)\le2n-2 ,
\]
with sum zero if $F$ has no edges. The result follows.
\end{proof}

\subsection{Longer paths}

We apply the extension argument of Chu, Park and Ryu~\cite[Proposition~4.1]{CPR}
with $g_k(m-2)$ in place of the conjectured bound.

\begin{corollary}\label{cor:long}
Let $k\ge2$ and $m\ge4$. Every $k$-strong digraph $D$ with
$\delta^0(D)\ge g_k(m-2)$ contains a path $P$ of order $m$ such
that $D-A(P)$ is $k$-strong. In particular, it suffices that
\[
 \delta^0(D)\ge \min\{2k(m-2),\,15k+33(m-2)-32\}.
\]
\end{corollary}

\begin{proof}
Put $t=m-2$. Section~\ref{sec:applications} gives
$\delta^0(D)\ge g_k(t)\ge2k+t-1\ge k+t$. Choose a path
$Q=v_1\cdots v_t$ with $D-V(Q)$ $k$-strong. Each vertex of $Q$
has at least $\delta^0(D)-(t-1)\ge k+1$ neighbors in each direction
outside $Q$. Choose distinct $x,y$ outside $Q$ with
$xv_1,v_ty\in A(D)$, and put $P=xQy$.

Deleting $A(P)$ leaves $D-V(Q)$ intact. Each vertex of $Q$ loses at
most one neighbor in each direction outside $Q$, so at least $k$
remain in each direction. After fewer
than $k$ vertex deletions the surviving part of $D-V(Q)$ is strong,
and every surviving vertex of $Q$ still has an arc in each direction
to that part. Thus $D-A(P)$ is $k$-strong. The explicit bound
follows from \eqref{eq:g}.
\end{proof}

For $k\ge2$ and $m\ge4$,
$g_k(m-2)\ge2k+m-3>\max\{k+1,m-1\}$. Thus Corollary~\ref{cor:long}
does not attain the bound in~\cite[Conjecture~1.4]{CPR}.

\Needspace{9\baselineskip}
\section*{Declaration of generative AI use}
Generative AI tools were used to assist in exploring proof strategies,
simplifying proofs, and drafting and revising this manuscript.
The authors have reviewed and revised the manuscript, verified all
mathematical arguments and results, and take full responsibility for
its content.

\Needspace{12\baselineskip}

\end{document}